\documentclass[11pt,a4paper]{article}
\usepackage[margin=27mm,top=23mm,bottom=24mm,footskip=11mm]{geometry}
\usepackage[T1]{fontenc}
\usepackage{lmodern}
\usepackage{amsmath,amssymb,amsthm}
\usepackage{microtype}
\usepackage[hidelinks]{hyperref}
\hypersetup{
  pdftitle={Sharp bounds for piercing d-intervals},
  pdfauthor={Chaya Keller},
  pdfsubject={The (p,r)-property for unions of intervals on the line}}
\newtheorem{theorem}{Theorem}
\newcommand{\F}{\mathcal F}

\newcommand{\heading}[1]{\par\medskip\noindent\textbf{#1.}\enspace}
\title{Sharp bounds for piercing $d$-intervals}
\author{Chaya Keller\textsuperscript{1,2}}
\date{}
\makeatletter
\renewcommand{\maketitle}{%
  \begingroup\centering
  {\LARGE\bfseries\@title\par}\vspace{10pt}
  {\large\@author\par}\vspace{6pt}
  {\small
    \textsuperscript{1}Institute for the Theory of Computing,
    The Stein Faculty of Computer and Information Science,\\
    Ben-Gurion University of the Negev, Be'er Sheva, Israel\\
    \textsuperscript{2}School of Computer Science, Ariel University, Israel\par}
  \vspace{3pt}
  {\small\ttfamily
    \href{mailto:chayak@bgu.ac.il}{chayak@bgu.ac.il} \par}
  \endgroup}
\makeatother

\makeatletter
\ifdefined\abx@aux@refcontext\else
  \def\abx@aux@refcontext#1{\endinput}
  \AtBeginDocument{\let\abx@aux@refcontext\@undefined}
\fi
\makeatother

\begin{document}
\maketitle

\begin{abstract}
For every fixed $r\ge 2$, we give a simple construction of a finite family
of $d$-intervals on the line in which every $r$ members have a common
point, yet $\Omega_r(d^{r/(r-1)})$ points are needed to pierce the family.
This bound is tight up to a constant factor depending only on $r$.
For $r=3$, the resulting bound of $\Theta(d^{3/2})$ answers a question
of Matou\v{s}ek from 2001. For $r=2$, the bound of $\Theta(d^2)$ answers
questions of Alon and Tardos from 1998.
\end{abstract}

\section{Introduction}

A \emph{$d$-interval} is a nonempty union of at most $d$ closed bounded
intervals on the real line. A set of points \emph{pierces} a family $\F$ if it meets
every member of $\F$. The \emph{piercing number} $\tau(\F)$ is the minimum
size of such a set.

How large can $\tau(\F)$ be if every $r$ members of $\F$ have a common
point? More generally, for integers $p\ge r\ge 2$, a family has the
\emph{$(p,r)$-property} if among any $p$ members some $r$ have a common
point. Let $H_d(p,r)$ be the maximum of $\tau(\F)$ over all finite
families $\F$ of $d$-intervals with this property and $|\F|\ge p$.
Our first question asks for $H_d(r,r)$.

Gy\'arf\'as and Lehel~\cite[Theorems~5 and~6]{GL70}
proved that $H_d(p,2)$ is finite and that $H_2(2,2)=3$.
In 1985, Gy\'arf\'as and Lehel~\cite[pp.~177--178]{GL85} called
$H_d(r,r)$ the \emph{$r$th Gallai number} of $d$-intervals.
They described the lower bound
$H_d(r,r)\ge \lceil rd/(r-1)\rceil-1$ due to Lehel~\cite{Leh}.
For $d\ge 2$ they gave the exact values $H_d(d+1,d+1)=d$ and
$H_d(d,d)=d+1$, leaving the range $2\le r<d$ open.

\heading{The $r=3$ case}
In 2001, Matou\v{s}ek~\cite[p.~284]{Mat} asked whether $H_d(3,3)$ is
nearly linear in $d$, nearly quadratic, or somewhere in between.
He singled out $d^{3/2}$ as a possible answer.
Zerbib~\cite[Theorem~1.2]{Zer} proved that
$H_d(3,3)=O(d^{3/2})$.
Lehel's bound gives $H_d(3,3)\ge\lceil 3d/2\rceil-1$.
Our starting point is the construction in~\cite[Proposition~3.3]{KS},
where we proved $H_d(3,3)\ge d$ by cutting small holes in a single interval.

\heading{The $r=2$ case}
The $(p,2)$-property means that no $p$ members of $\F$ are pairwise
disjoint. Gy\'arf\'as and Lehel~\cite[Problem~5.5]{GL85} asked whether
$H_d(2,2)$ is linear in $d$ and suggested that $2d-1$ might be the
exact value.

In 1995, Tardos~\cite[Corollary~6.5]{Tar95} used topological methods to
prove that $H_2(p,2)\le 8(p-1)$. A year later, K\'arolyi and
Tardos~\cite[Theorem~2.1]{KT} obtained $H_d(p,2)=O_d(p^d)$ for general $d$.
In 1997, Kaiser~\cite[Theorem~1.2]{Kai} proved that
\[
  H_d(p,2)\le (d^2-d+1)(p-1).
\]
Kaiser~\cite[p.~203]{Kai} asked for better lower bounds and suggested
that no subquadratic function of $d$ could replace $d^2-d+1$.

In 1998, Alon~\cite{Alo} gave a short elementary proof of the bound
$2d^2(p-1)$ and asked whether the quadratic dependence on $d$ is
necessary. In a survey published the same year, Tardos~\cite[Section~5]{Tar}
asked for the order of magnitude of $H_d(2,2)$, the maximum piercing
number of a pairwise intersecting family of $d$-intervals on a line.

A lower bound for $H_d(2,2)$ immediately gives one for $H_d(p,2)$.
Place $p-1$ copies of a pairwise intersecting family in disjoint intervals
of the line. Among any $p$ members two belong to the same copy, and each
copy must be pierced separately. Thus
$H_d(p,2)\ge(p-1)H_d(2,2)$.

The lower bounds for $H_d(2,2)$ remained linear in $d$.
Kaiser~\cite{KaiTh} obtained $2d-2$, and Dumitrescu~\cite[Sections~3--4]{Dum}
gave another construction attaining Lehel's bound of $2d-1$.
In 2001, Matou\v{s}ek~\cite[Theorem~1.1(i)]{Mat} proved that
$H_d(p,2)=\Omega((p-1)d^2/\log d)$. This ruled out linear growth
in $d$ and left a logarithmic gap.
In 2002, Alon~\cite[Theorem~1.1 and Section~5]{AloTree} considered a more general setting of
families of subgraphs of a tree $G$, each with at most $d$ connected
components. He proved that if no $p$ members are pairwise vertex-disjoint,
then $2d^2(p-1)$ vertices suffice to meet them all. He asked whether the
factor $\log d$ in the denominator of the lower bound is necessary.

For expositions of Alon's 1998 proof and Matou\v{s}ek's construction, see
Matou\v{s}ek and G\"artner~\cite[Section~8.6]{MG} and Bj\"orner,
Matou\v{s}ek and Ziegler~\cite{BMZ}, respectively.
In his 2003 survey of the $(p,r)$-problem, Eckhoff~\cite[Section~5, (5.9)]{Eck}
showed that $H_2(p,r)\le p-r+4$ for $p\ge r\ge 6$.
For arbitrary $d$ and $p\ge r\ge 2$,
Zerbib~\cite[Theorem~1.3]{Zer} proved that
$H_d(p,r)=O_{p,r}(d^{r/(r-1)})$.
Su and Zerbib~\cite{SZ} applied this bound to approval voting.

\heading{Our result}
In~\cite[Theorem~1.1]{KS} we proved that $H_d(p,r)=O(p\,d^{r/(r-1)})$.
This gives linear dependence on $p$ for $r\ge 3$, as Kaiser had already
obtained for $r=2$. The surprisingly simple construction in Theorem~\ref{thm:main} shows that
this bound is tight for every fixed $r$.

\begin{theorem}\label{thm:main}
Fix an integer $r\ge 2$. For every integer $d\ge 1$ there is a finite
family $\F$ of $d$-intervals with $|\F|\ge r$ such that every $r$
members have a common point and
\[
   \tau(\F)\ge c_r d^{r/(r-1)},
\]
where $c_r>0$ depends only on $r$. Consequently, for all $p\ge r$,
\[
   H_d(p,r)=\Theta_r\!\bigl(p\,d^{r/(r-1)}\bigr).
\]
\end{theorem}

To see the second assertion, first enlarge $\F$ if necessary to have
at least $p$ members by adding distinct intervals containing its union.
Since $|\F|\ge r$, any subfamily of at most $r$ original members has a
common point. Thus every $r$ members of the enlarged family still intersect. Take $t=\lfloor(p-1)/(r-1)\rfloor$ copies of $\F$
in disjoint intervals. Since $t(r-1)<p$, among any $p$ members at least
$r$ belong to the same copy. Each copy must be pierced separately, so
$H_d(p,r)\ge t\,\tau(\F)=\Omega_r(p\,d^{r/(r-1)})$.

In particular, $H_d(3,3)=\Theta(d^{3/2})$, as suggested by Matou\v{s}ek,
and $H_d(2,2)=\Theta(d^2)$, answering Tardos's question. For every
$p\ge 2$ we obtain $H_d(p,2)=\Theta((p-1)d^2)$, answering both questions
of Alon.\footnote{Indeed, the lower bound for trees holds even for a path.
Use the distinct component endpoints, in increasing order, as the vertices of a path. Each
member induces at most $d$ components on the vertices it contains.
The $(p,2)$-property is preserved, since the leftmost point of any
nonempty intersection is an endpoint. Any vertex set piercing the
subgraphs also pierces the original family.}

\heading{A colorful version}
Frick and Zerbib~\cite[Theorem~1.3(1)]{FZ} proved that if each of $k$
color classes of $d$-intervals has piercing number at least $k$, then
there is a \emph{rainbow matching} of size at least $\lceil k/(d^2-d+1)\rceil$.
A rainbow matching consists of pairwise disjoint members of distinct colors.\footnote{
For a survey of the topological proofs of these piercing theorems and
their colorful extensions, see McGinnis and Zerbib~\cite[Section~3.2]{MZ}.}

Our construction shows that this is tight up to a constant factor.
Take $\lceil k/(c_2d^2)\rceil$ disjoint copies of the pairwise
intersecting family in Theorem~\ref{thm:main}. Use the same
family in the same positions for each of the $k$ colors.
Each copy requires at least $c_2d^2$ points, so each color class
requires at least $k$. Yet any matching uses at most one member per
copy. Thus the optimal guarantee has order $\lceil k/d^2\rceil$.

\section{The construction}\label{sec:proof}

\noindent
We start with sets $B_1,\ldots,B_m$, each a union of about $d/2$
closed intervals. This leaves room for about $d/2$ holes in each set.
We want every $r$ of the $B_i$'s to share a whole unit interval, so that
they still meet after the deletions. At the same time, we want no point
to lie in more than $r$ of the $B_i$'s.

\begin{proof}[Proof of Theorem~\ref{thm:main}]
Fix $r\ge 2$. It suffices to consider large $d$, as for bounded $d$
we can take $r$ nested intervals and decrease $c_r$ if necessary. Set
\[
  m=\left\lfloor\left(\frac{(r-1)!\,d}{2}\right)^{1/(r-1)}
               \right\rfloor+1,
  \qquad h=d-\binom{m-1}{r-1}.
\]
Then $m\ge r$ for large $d$, and $\binom{m-1}{r-1}\le (m-1)^{r-1}/(r-1)!\le d/2$, so $h\ge d/2$.
For example, when $r=3$ we have $m=\lfloor\sqrt d\rfloor+1$ and
$h=d-\binom{m-1}{2}\ge d/2$.

\smallskip
\noindent\emph{The sets $B_i$.}
For every $r$-element subset $A$ of $[m]=\{1,\ldots,m\}$, take a closed
unit interval $J_A$ on the line, with all these intervals pairwise
disjoint. For each $i\in[m]$, put
\[
   B_i=\bigcup_{\substack{A\subseteq[m],\ |A|=r\\ i\in A}} J_A .
\]
Each $B_i$ consists of $\binom{m-1}{r-1}=d-h$ intervals.
Each point of $J_A$ lies in precisely the $r$ sets $B_i$ with $i\in A$.
This gives both properties we wanted.
When $r=3$, the $\binom{m-1}{2}\le d/2$ intervals of $B_i$ correspond to
the triples containing $i$. For distinct $i,j,\ell$, we have
$B_i\cap B_j\cap B_\ell=J_{\{i,j,\ell\}}$, and no point belongs to more
than three of the sets $B_i$.

\smallskip
\noindent\emph{Cutting the holes.}
By compactness, each $B_i$ has a finite cover $\mathcal U_i$ by open
intervals of length less than $1/(rh)$, each meeting $B_i$.
Let $\F_i$ consist of all sets obtained from $B_i$ by deleting
\emph{exactly} $h$ distinct intervals of this cover. Thus
\[
  \F_i=\left\{B_i\setminus\bigcup_{U\in\mathcal V}U:
            \mathcal V\subseteq\mathcal U_i,\ |\mathcal V|=h\right\},
  \qquad \F=\bigcup_{i=1}^m\F_i .
\]
Deleting an open interval can split at most one component into two,
and all remaining components are closed. Hence each member of $\F$
is a union of at most $\binom{m-1}{r-1}+h=(d-h)+h=d$ closed intervals.
When $r=3$, we delete exactly $h=d-\binom{m-1}{2}$ open intervals of length
less than $1/(3h)$ from $B_i$, leaving at most $d$ closed intervals.

\smallskip
\noindent\emph{Why do any $r$ members intersect?}
Take $F_j\in\F_{i_j}$ for $j=1,\ldots,r$. The indices $i_j$ need
not be distinct. Choose an $r$-element set $A\subseteq[m]$ containing
all of them. Before the deletions, all $r$ sets contained $J_A$.
The $rh$ deleted intervals have total length less than
$rh\cdot 1/(rh)=1$. They cannot cover $J_A$, so some point of $J_A$
remains in all $r$ sets.

\smallskip
\noindent\emph{How many points are needed?}
Let $T$ pierce $\F$. We claim that $|T\cap B_i|\ge h+1$ for each $i$.
Suppose that $|T\cap B_i|\le h$. For each $x\in T\cap B_i$, choose
an interval of $\mathcal U_i$ containing $x$. If we have chosen fewer
than $h$ distinct intervals, add further intervals of the cover until
we have exactly $h$. This is always possible, since covering even one
unit interval requires more than $rh$ such intervals. Deleting the
chosen intervals from $B_i$ gives a member of $\F_i$ missed by $T$,
a contradiction.

Finally, each point of $T$ lies in at most $r$ of the sets $B_i$. Counting incidences gives
\[
  r|T|\ \ge\ \sum_{i=1}^m |T\cap B_i|\ \ge\ m(h+1).
\]
Since $m=\Theta_r(d^{1/(r-1)})$ and $h\ge d/2$, we obtain\footnote{In the statement of the theorem we required also $|\F|\ge r$. Indeed, \(
|\mathcal F|\ge \tau(\mathcal F)
\) always and \(
\tau(\mathcal F)\ge \frac{m(h+1)}{r}
\ge h+1\ge \frac d2+1\ge r
\) for sufficiently large $d$.}
$\tau(\F)=\Omega_r(d^{r/(r-1)})$.
\end{proof}

\heading{AI disclosure}
The idea for the construction was suggested by OpenAI's GPT-6.3.
The author rewrote the proof in a human-comprehensible form.


\begingroup
\small
\begin{thebibliography}{99}
\setlength{\itemsep}{3pt}

\bibitem{Alo}
N.~Alon, \href{https://doi.org/10.1007/PL00009349}{Piercing $d$-intervals},
\emph{Discrete Comput. Geom.} \textbf{19} (1998), 333--334.

\bibitem{AloTree}
N.~Alon, \href{https://doi.org/10.1016/S0012-365X(02)00427-2}{Covering a hypergraph of subgraphs},
\emph{Discrete Math.} \textbf{257} (2002), 249--254.

\bibitem{BMZ}
A.~Bj\"orner, J.~Matou\v{s}ek and G.~M.~Ziegler,
\href{https://doi.org/10.1007/978-3-319-44479-6_10}{Using Brouwer's fixed point theorem},
in \emph{A Journey Through Discrete Mathematics}, Springer, 2017, 221--271.

\bibitem{Dum}
A.~Dumitrescu, \href{https://www.cccg.ca/proceedings/1999/c10.pdf}{On two lower bound constructions},
in \emph{Proc. 11th Canadian Conference on Computational Geometry}, 1999, 111--114.

\bibitem{Eck}
J.~Eckhoff, \href{https://doi.org/10.1007/978-3-642-55566-4_16}{A survey of the Hadwiger--Debrunner $(p,q)$-problem},
in \emph{Discrete and Computational Geometry}, Algorithms Combin. \textbf{25},
Springer, Berlin, 2003, 347--377.

\bibitem{FZ}
F.~Frick and S.~Zerbib,
\href{https://doi.org/10.1007/s00493-018-3891-1}{Colorful coverings of polytopes and piercing numbers of colorful $d$-intervals},
\emph{Combinatorica} \textbf{39} (2019), 627--637.

\bibitem{GL70}
A.~Gy\'arf\'as and J.~Lehel,
\href{https://www.renyi.hu/~gyarfas/Cikkek/02_GyarfasLehel_AHellyTypeProblemInTrees.pdf}{A Helly-type problem in trees},
in \emph{Combinatorial Theory and its Applications} (Balatonf\"ured, 1969),
Colloq. Math. Soc. J\'anos Bolyai \textbf{4}, North-Holland, 1970, 571--584.

\bibitem{GL85}
A.~Gy\'arf\'as and J.~Lehel,
\href{https://doi.org/10.1016/0012-365X(85)90045-7}{Covering and coloring problems for relatives of intervals},
\emph{Discrete Math.} \textbf{55} (1985), 167--180.

\bibitem{Kai}
T.~Kaiser, \href{https://doi.org/10.1007/PL00009315}{Transversals of $d$-intervals},
\emph{Discrete Comput. Geom.} \textbf{18} (1997), 195--203.

\bibitem{KaiTh}
T.~Kaiser, \emph{Piercing problems and topological methods},
Ph.D. thesis, Charles University, Prague, 1998.

\bibitem{KT}
G.~K\'arolyi and G.~Tardos,
\href{https://doi.org/10.1007/BF01844847}{On point covers of multiple intervals and axis-parallel rectangles},
\emph{Combinatorica} \textbf{16} (1996), 213--222.

\bibitem{KS}
C.~Keller and S.~Smorodinsky, \emph{Quantitative $(p,q)$-theorems for unions of convex sets},
revised manuscript, 2026. For the upper bound and the construction cited here,
see also Theorem~1.5 and Section~3.3, respectively, of the earlier version,
\href{https://arxiv.org/abs/2608.13176v1}{arXiv:2608.13176v1}.

\bibitem{Leh}
J.~Lehel, \href{https://doi.org/10.1016/S0195-6698(88)80035-0}{Gallai-type results for multiple boxes and forests},
\emph{European J. Combin.} \textbf{9} (1988), 113--120.

\bibitem{Mat}
J.~Matou\v{s}ek, \href{https://doi.org/10.1007/s00454-001-0037-8}{Lower bounds on the transversal numbers of $d$-intervals},
\emph{Discrete Comput. Geom.} \textbf{26} (2001), 283--287.

\bibitem{MG}
J.~Matou\v{s}ek and B.~G\"artner,
\href{https://doi.org/10.1007/978-3-540-30717-4}{\emph{Understanding and Using Linear Programming}},
Springer, 2007.

\bibitem{MZ}
D.~McGinnis and S.~Zerbib,
\href{https://arxiv.org/abs/2408.03921}{Using the KKM theorem},
arXiv:2408.03921, 2024.

\bibitem{SZ}
F.~E.~Su and S.~Zerbib,
\href{https://doi.org/10.1016/j.mathsocsci.2019.06.007}{Piercing numbers in approval voting},
\emph{Math. Social Sci.} \textbf{101} (2019), 65--71.

\bibitem{Tar95}
G.~Tardos, \href{https://doi.org/10.1007/BF01294464}{Transversals of 2-intervals, a topological approach},
\emph{Combinatorica} \textbf{15} (1995), 123--134.

\bibitem{Tar}
G.~Tardos, \href{https://www.renyi.hu/~tardos/ecm2.pdf}{Transversals of $d$-intervals---comparing three approaches},
in \emph{European Congress of Mathematics}, Vol.~II (Budapest, 1996),
Progr. Math. \textbf{169}, Birkh\"auser, Basel, 1998, 234--243.

\bibitem{Zer}
S.~Zerbib, \href{https://doi.org/10.1016/j.disc.2018.12.019}{The $(p,q)$ property in families of $d$-intervals and $d$-trees},
\emph{Discrete Math.} \textbf{342} (2019), 1089--1097.
\end{thebibliography}
\endgroup
\end{document}